%% file: main.tex
\documentclass{amsart}

\usepackage[
    top=0.6in,
    bottom=1in,
    left=1in,
    right=1in
]{geometry}

\usepackage{graphicx}
\usepackage{tikz-cd}
\usepackage{multicol}
\usepackage{pifont}
\usepackage{setspace}
\usepackage{tikz}

\input{pre}
\usepackage[colorlinks=true, allcolors=cyan]{hyperref}

\title{A zero-sum jump system on a digraph}
\author{Yiming Li, Matt DeVos}

\begin{document}

\begin{abstract}
There is a natural zero-sum jump system associated with a digraph (or a digraph with upper and lower bounds on the edges) that appears implicitly in some well-known classical theorems of Hoffman and Edmonds-Giles.  This jump system appears explicitly in Murota's more recent theory of discrete convex analysis, which extends these classical results.  This paper aims to give a gentle introduction to this jump system for the graph theorist.  We give a new short proof of a theorem of Lov\'asz characterizing when $\zero$ lies in a zero-sum jump system.  Then (following Murota) we show how this implies several results on digraphs including Hoffman's circulation theorem and a generalization due to Edmonds and Giles.
\end{abstract}

\maketitle

In 1995, Bouchet and Cunningham~\cite{BouchetCunningham1995} introduced the notion of a jump system, a delightful algebraic structure that simultaneously generalizes matroids and degree sequences of graphs.  This definition is quite simple to state, so we will get right to it after some basics.  Throughout, we assume $V$ is a finite set, and we will work in the space ${\mathbb Z}^V$.  We use the $L_1$ metric, so for $\vx,\vy \in {\mathbb Z}^V$ we define $\mathrm{dist}(\vx,\vy) = \sum_{v \in V} | \vx_v - \vy_v |$.  We say that the point $\vx'$ is a \emph{step} from $\vx$ to $\vy$ if $\mathrm{dist}(\vx,\vx') = 1$ and $\mathrm{dist}(\vx',\vy) = \dist(\vx,\vy) - 1$, and we let $S(\vx,\vy)$ denote the set of all such steps.  

\begin{definition}
    A finite nonempty set $\js \subseteq {\mathbb Z}^V$ is a \emph{jump system} if the following \emph{two-step} exchange rule is satisfied: 
    \begin{itemize}
    \item For every $\vx,\vy \in \js$ and every $\vx' \in S(\vx,\vy)$, either $\vx' \in \js$, or there exists $\vx'' \in S(\vx',\vy)$ so that $\vx'' \in \js$.
    \end{itemize}
\end{definition}

For the sake of historical perspective, let us comment that jump systems $\js \subseteq \{0,1\}^V$ correspond to delta-matroids, a structure introduced independently by Bouchet~\cite{Bouchet1987}, Chandrasekaran and Kabadi~\cite{ChandrasekaranKabadi1988}, and Dress and Havel~\cite{DressHavel1986}, under different names. Specializing further, a constant-sum delta-matroid is equivalent to a matroid (the vectors correspond to the bases). However, we will not concern ourselves further with these structures, preferring instead to focus attention on jump systems.

One very appealing feature of jump systems is that they are closed under numerous basic operations. For instance, if $\js \subseteq {\mathbb Z}^V$ is a jump system and $\vx \in {\mathbb Z}^V$, then it follows immediately from the definition that the set $\vx + \js = \{ \vx + \vy \mid \vy \in \js \}$ is also a jump system (called a \emph{shift} of $\js$). Similarly, $-\js = \{ -\vy \mid \vy \in \js \}$ is a jump system (called the \emph{negation} of $\js$). More generally, if $v \in V$, then we may obtain a jump system from $\js$ by negating coordinate $v$ in every vector. These operations are all isometries that automatically preserve the two-step axiom. If $v \in V$ and there exists $\vx \in \js$ with $a \le \vx_v \le b$, then it follows immediately from the axiom that $\js' = \{ \vx \in \js \mid a \le \vx_v \le b \}$ is a jump system. The following theorem, due to Bouchet and Cunningham, shows the more interesting fact that jump systems are closed under sums.

\begin{theorem}[Bouchet and Cunningham~\cite{BouchetCunningham1995}]
If $\js,\kk \subseteq {\mathbb Z}^V$ are jump systems, then
\[
    \js + \kk = \{ \vx + \vy \mid \vx \in \js \text{ and } \vy \in \kk \}
\]
is a jump system.
\end{theorem}

This theorem has a short elementary proof due to Seb\"o, appearing in Bouchet and Cunningham's original paper on the subject. Our goal in this article is to show how to derive several significant theorems in graph theory using only the aforementioned basic features of jump systems. First, let us use the above theorem to define two jump systems of interest.

Let $G=(V,E)$ be a graph, and for every $e=uv\in E$ we let $\js_e=\{\zero,\ve_u+\ve_v\}$ (here $\ve_u\in{\mathbb Z}^V$ denotes the standard basis vector with 1 in coordinate $u$ and 0 elsewhere). It is immediate that every $\js_e$ is a jump system, so by the above theorem, $\js_G=\sum_{e\in E}\js_e$ is a jump system. Observe from this construction that $\vx\in\js_G$ if and only if $\vx$ is the degree sequence of a spanning subgraph of $G$.

Next suppose that $D=(V,E)$ is a digraph, and for every $e=(u,v)\in E$ let $\js_e=\{\zero,\ve_u-\ve_v\}$. As before, we find that $\js_D=\sum_{e\in E}\js_e$ is a jump system. This time $\vx\in\js_D$ if and only if there exists a spanning subdigraph $H$ of $D$ with the property that $\vx_v=\mathrm{deg}_H^+(v)-\mathrm{deg}_H^-(v)$ for every $v\in V$.

If $\vx\in{\mathbb Z}^V$ and $S\subseteq V$, then we let $\vx(S)=\sum_{v\in S}\vx_v$. We call a set $\js\subseteq{\mathbb Z}^V$ \emph{constant-sum} (\emph{zero-sum}) if $\vx(V)$ is constant (zero) over all $\vx\in\js$. Note that $\js_D$ is zero-sum for every digraph $D$. For a graph $G$, the question of whether a given nonnegative integer vector $\vx$ belongs to $\js_G$ is the so-called $f$-factor problem, which was solved by Tutte~\cite{Tutte1952}, generalizing his famous 1-factor theorem on perfect matchings. In a powerful paper, Lov\'asz~\cite{Lovasz1997} considers the more general membership problem of determining whether a given vector lies in an arbitrary jump system. Lov\'asz obtains an involved generalization of Tutte's $f$-factor theorem, but for constant-sum jump systems he gives a simple characterization. By shifting, this latter result is equivalent to the following.

\begin{theorem}[Lov\'asz~\cite{Lovasz1997}]
\label{main}
If $\js \subseteq {\mathbb Z}^V$ is a zero-sum jump system and $\zero \notin \js$, then there exists $A \subseteq V$ so that $\vx(A) > 0$ for every $\vx \in \js$.
\end{theorem}

This result also appears in the work of Murota~\cite{Murota2003}, in whose theory constant-sum jump systems are known as $M$-convex sets. Kabadi and Sridhar~\cite{KabadiSridhar2005} also obtain this result using $\Delta$-matroids and matroid theory. However, there is a natural direct proof that deserves mention, and our goal here is to present it and see some applications. But we begin with the applications. We say that $\js$ is \emph{positive}, \emph{negative}, \emph{nonpositive}, or \emph{nonnegative} on a set $A \subseteq V$ if every $\vx \in \js$ has $\vx(A)$ with the corresponding property.

\begin{theorem}[Hall~\cite{Hall1935}]
Let $G=(V,E)$ be a graph with bipartition $(A,B)$ and assume $|A|=|B|=n$. If $G$ does not have a perfect matching, then there exists $X \subseteq A$ so that $|N(X)|<|X|$.
\end{theorem}

\begin{proof}
Define a digraph $D=(V,E)$ by orienting every edge from $A$ to $B$, and let $\vx\in{\mathbb Z}^V$ be given by $\vx_v=1$ if $v\in A$ and $\vx_v=-1$ if $v\in B$. If $\vx\in\js_D$, then $G$ has the desired matching. Otherwise $\zero\notin-\vx+\js_D$, and we may choose $S\subseteq V$ so that $-\vx+\js_D$ is negative on $S$. Let $S_A=S\cap A$ and $S_B=S\cap B$. Let $H$ be the spanning subdigraph of $D$ containing precisely the edges from $S_A$ to $B\setminus S_B$, and let $\vw\in\js_D$ be its corresponding signed degree vector. Now the proof follows from
\[
0>-\vx(S)+\vw(S)
=-|S_A|+|S_B|+|E(H)|
\ge -|S_A|+|N(S_A)|. \qedhere
\]
\end{proof}

For a digraph $D=(V,E)$, we may view an element $\vf\in{\mathbb Z}^E$ as an integer-valued flow on the edges. For every $F\subseteq E$, we write $\vf(F)=\sum_{e\in F}\vf_e$. We define the \emph{boundary vector} $\partial\vf\in{\mathbb Z}^V$ by the following rule (here $\delta^+(S)$ and $\delta^-(S)$ denote the sets of edges leaving and entering $S$, respectively):
\[
(\partial\vf)_v=\vf(\delta^+(v))-\vf(\delta^-(v)).
\]
Thinking in terms of flows, the above quantity tells us the net outward flow at each vertex, and accordingly, we call $\vf$ a \emph{circulation} if $\partial\vf=\zero$. The following key identity holds for every $S\subseteq V$ and follows from the observation that edges with both or neither endpoint in $S$ contribute nothing to the left-hand side:
\[
(\partial\vf)(S)=\vf(\delta^+(S))-\vf(\delta^-(S)).
\]
Two key consequences of the above are $(\partial\vf)(V)=0$ for every $\vf\in{\mathbb Z}^E$ and $\vf(\delta^+(S))-\vf(\delta^-(S))=0$ for every circulation $\vf$. The following theorem of Hoffman considers the problem of finding a circulation in a digraph where each edge is equipped with upper and lower bounds on its permitted value.

\begin{theorem}[Hoffman~\cite{Hoffman1960}]
Let $D=(V,E)$ be a digraph and let $\ell,u\in{\mathbb Z}^E$ satisfy $\ell\le u$. Then one of the following holds:
\begin{itemize}
    \item There exists a circulation $\vf\in{\mathbb Z}^E$ satisfying $\ell\le\vf\le u$.
    \item There exists $S\subseteq V$ so that $\ell(\delta^+(S))>u(\delta^-(S))$.
\end{itemize}
\end{theorem}

\begin{proof}
For every edge $e=(a,b)$, define the zero-sum jump system $\js_e^{\ell,u}\subseteq{\mathbb Z}^V$ by
\[
    \js_e^{\ell,u}:= \{k(\ve_a-\ve_b)\mid k\in{\mathbb Z},\ \ell(e)\le k\le u(e)\}.
\]
Now $\js_D^{\ell,u}=\sum_{e\in E}\js_e^{\ell,u}$ is a zero-sum jump system that can also be expressed as
\[
    \js_D^{\ell,u}=\{\partial\vf\mid\vf\in{\mathbb Z}^E,\ \ell\le\vf\le u\}.
\]
If $\zero\in\js_D^{\ell,u}$, we have the first outcome. Otherwise, there exists $S\subseteq V$ so that $\js_D^{\ell,u}$ is positive on $S$, and the result follows from
\[
    0<\min_{\vx\in\js_D^{\ell,u}}\vx(S)
    =\ell(\delta^+(S))-u(\delta^-(S)). \qedhere
\]
\end{proof}

There is a common generalization of Hall's and Hoffman's theorems, due to Edmonds and Giles~\cite{EdmondsGiles1977}, which also encompasses matroid intersection and the max-flow min-cut theorem of Ford and Fulkerson. In our language, it follows from essentially the same argument.

\begin{theorem}[Edmonds and Giles~\cite{EdmondsGiles1977}]
Let $D=(V,E)$ be a digraph, let $\ell,u\in{\mathbb Z}^E$ satisfy $\ell\le u$, and let $\js\subseteq{\mathbb Z}^V$ be a zero-sum jump system. Then one of the following holds:
\begin{itemize}
    \item There exists $\vf\in{\mathbb Z}^E$ satisfying $\ell\le\vf\le u$ and $\partial\vf\in\js$.
    \item There exists $S\subseteq V$ so that
    \[
        \max_{\vx\in\js}\vx(S)
        <\ell(\delta^+(S))-u(\delta^-(S)).
    \]
\end{itemize}
\end{theorem}

\begin{proof}
We adopt the same jump system $\js_D^{\ell,u}$ as in the previous proof. Now $\kk=\js_D^{\ell,u}-\js$ is a zero-sum jump system. If $\zero\in\kk$, then $\js\cap\js_D^{\ell,u}\neq\varnothing$ and we have the first outcome. Otherwise, there exists $S\subseteq V$ so that $\kk$ is positive on $S$, and the result follows from
\[
\begin{aligned}
0
&<\min_{\vz\in\kk}\vz(S)\\
&=\min_{\substack{\vx\in\js_D^{\ell,u}\\\vy\in\js}}
\{\vx(S)-\vy(S)\}\\
&=\ell(\delta^+(S))-u(\delta^-(S))
-\max_{\vy\in\js}\vy(S). \qedhere
\end{aligned}
\]
\end{proof}

Having demonstrated the utility of zero-sum jump systems for digraphs, we now turn our attention to giving a quick and clean proof of the key result of Lov\'asz, Theorem~\ref{main}, that we have been using.

One key feature of zero-sum jump systems that is vital to their structure is a simultaneous maximization/minimization property over nested subsets.

\begin{lemma}\label{lem:simultaneous}
Let $\js \subseteq {\mathbb Z}^V$ be a zero-sum jump system and let $A \subseteq B \subseteq V$. Then there exists $\vx \in \js$ that simultaneously maximizes $\vx(A)$ and $\vx(B)$. Similarly, there exists $\vy \in \js$ that simultaneously minimizes $\vy(A)$ and $\vy(B)$.
\end{lemma}

\begin{proof}
We prove the maximization statement, as the minimization statement follows by negating $\js$. Fix $\vy \in \js$ maximizing $\vy(A)$. Among all $\vx \in \js$ maximizing $\vx(B)$, choose one maximizing $\vx(A)$, and subject to this, minimizing $\dist(\vx,\vy)$.

Suppose $\vx(A)<\vy(A)$. Then there exists $i\in A$ with $\vx_i<\vy_i$. By the two-step axiom and the zero-sum property, there exists $j\in V$ with $\vx_j>\vy_j$ such that
\[
    \vx'=\vx+\ve_i-\ve_j\in\js.
\]
If $j\notin B$, then $\vx'(B)>\vx(B)$, a contradiction. If $j\in B\setminus A$, then $\vx'(B)=\vx(B)$ but $\vx'(A)>\vx(A)$, again a contradiction. Finally, if $j\in A$, then $\vx'(A)=\vx(A)$ and $\vx'(B)=\vx(B)$, but
\[
    \dist(\vx',\vy)=\dist(\vx,\vy)-2,
\]
contradicting our choice of $\vx$. Hence $\vx(A)=\vy(A)$, as desired.
\end{proof}

We shall only need this two-set version of simultaneous optimization in the proof below.

If $\js \subseteq {\mathbb Z}^V$ is a zero-sum jump system and $\vx,\vy \in \js$ are distinct, then the two-step axiom simplifies to imply that for every $\vx' \in S(\vx,\vy)$, there exists $\vx'' \in S(\vx',\vy) \cap \js$. Here $\vx''$ is obtained from $\vx$ by increasing one coordinate and decreasing another, and we call $\vx''$ a \emph{double-step} from $\vx$ toward $\vy$. This gives the following useful property.

\begin{lemma}
Let $\js \subseteq {\mathbb Z}^V$ be a zero-sum jump system. Then for every $v \in V$, the set
\[
    X_v = \{\vx_v \mid \vx \in \js\}
\]
is an interval of integers.
\end{lemma}

\begin{proof}
Let $a=\min X_v$ and $b=\max X_v$, and choose $\vx,\vy \in \js$ with $\vx_v=a$ and $\vy_v=b$. Whenever $\vx_v<\vy_v$, we may take a double-step from $\vx$ toward $\vy$ beginning with $\vx+\ve_v$. Since $\js$ is zero-sum, this double-step has the form $\vx+\ve_v-\ve_j$ for some $j\neq v$, increasing the $v$-coordinate by one. Repeating this process, we obtain every integer between $a$ and $b$.
\end{proof}

With this, we are ready for our new proof of Theorem~\ref{main}, the only novelty in this article.

\begin{proof}[Proof of Theorem~\ref{main}]
We proceed by induction on $|V|$, with the base case $|V|=1$ holding trivially. Assume $\zero\notin\js$. For the inductive step, choose $v\in V$ and let
\[
    \js'=\{\vx\in\js\mid\vx_v=0\}.
\]
If $\js'=\varnothing$, then by the preceding lemma, $\js$ is positive on either $\{v\}$ or $V\setminus\{v\}$, and we are done. Otherwise, $\js'$ is a zero-sum jump system on $V\setminus\{v\}$ after deleting coordinate $v$. By induction, there exists a partition $\{A,B\}$ of $V\setminus\{v\}$ so that $\js'$ is positive on $A$ and negative on $B$.

By the Lemma~\ref{lem:simultaneous}, choose $\vx\in\js$ simultaneously minimizing $\vx(A)$ and $\vx(A\cup\{v\})$. If $\vx(A)>0$ or $\vx(A\cup\{v\})>0$, then the proof is complete. So we may assume
\[
    \vx(A)\le 0
    \qquad\text{and}\qquad
    \vx(B)=-\vx(A\cup\{v\})\ge 0.
\]
Let $|\vx_v|=k$, and note that $k\neq 0$, since otherwise $\vx\in\js'$ contradicts $\vx(A)\le 0$. If $\vx_v=k>0$, then $\vx(A)\le-k$, while if $\vx_v=-k<0$, then $\vx(B)\ge k$.

Now fix $\vy\in\js'$. If $\vx_v=k>0$, take $k$ double-steps toward $\vy$, each time decreasing coordinate $v$ by one. Each double-step increases the sum on $A$ by at most one, so the resulting vector $\vz\in\js'$ satisfies
\[
    \vz(A)\le\vx(A)+k\le 0,
\]
contradicting that $\js'$ is positive on $A$.

Similarly, if $\vx_v=-k<0$, take $k$ double-steps toward $\vy$, each time increasing coordinate $v$ by one. Each double-step decreases the sum on $B$ by at most one, so the resulting vector $\vz\in\js'$ satisfies
\[
    \vz(B)\ge\vx(B)-k\ge 0,
\]
contradicting that $\js'$ is negative on $B$. This completes the proof.
\end{proof}

\bibliographystyle{alpha}
\bibliography{ref}
\end{document}

%% file: pre.tex
\usepackage{amsmath}
\usepackage{amssymb}
\usepackage{amsmath,amsfonts,amssymb}
\usepackage{amsthm}
\usepackage{enumitem}
\usepackage{xcolor}
\usepackage[utf8]{inputenc}
\usepackage{CJKutf8}

\newtheorem{theorem}{Theorem}[section]

\newtheorem{lemma}[theorem]{Lemma}

\theoremstyle{definition}
\newtheorem{definition}[theorem]{Definition}

\theoremstyle{remark}

\newcommand{\ve}{\mathbf{e}}
\newcommand{\vf}{\mathbf{f}}

\newcommand{\vx}{\mathbf{x}}
\newcommand{\vy}{\mathbf{y}}
\newcommand{\vz}{\mathbf{z}}
\newcommand{\vw}{\mathbf{w}}

\newcommand{\zero}{\mathbf{0}}

\DeclareMathOperator{\dist}{dist}

\newcommand{\RNum}[1]{\uppercase\expandafter{\romannumeral #1\relax}}

\DeclareMathOperator{\js}{J}
\DeclareMathOperator{\kk}{K}